\documentclass[ijoc]{informs3}
\OneAndAHalfSpacedXI
\usepackage{natbib}
 \bibpunct[, ]{(}{)}{,}{a}{}{,}%
 \def\bibfont{\small}%
\TheoremsNumberedThrough
\ECRepeatTheorems
\EquationsNumberedThrough
\usepackage{amsmath,amssymb,booktabs,graphicx,enumitem,algorithm,algpseudocode}
\usepackage[capitalize]{cleveref}
\newcommand{\R}{\mathbb{R}}

\begin{document}
\RUNAUTHOR{Livne}
\RUNTITLE{Near-linear bilevel congestion network design}
\TITLE{A Near-Linear-Time Solver for Bilevel Congestion Network Design
via Directed Nonlinear Laplacian Flow}
\ARTICLEAUTHORS{%
\AUTHOR{Oren E. Livne}
\AFF{Pine Birch Analytics, 35 Kelinger Rd, Churchville, PA 18966-1033, Tel. 312-533-9130, \EMAIL{oren.livne@gmail.com}}
}
\ABSTRACT{
Bilevel traffic network design---optimizing tolls or capacities over a lower-level user
equilibrium---is nonconvex and NP-hard; every practical method requires, at each outer step, an
equilibrium solve and an equilibrium sensitivity. The sensitivity has been near-linear in the number
of design variables since Tobin and Friesz (1988), but computing it requires factorizing the
equilibrium Jacobian, and that factorization grows superlinearly with network size, capping exact
design methods near a hundred links while forward assignment reaches metropolitan scale.
We remove that bottleneck. The directed user equilibrium with separable costs is a source-form
nonlinear Laplacian flow (NLF) $B\rho(B^\top\phi-\tau)=d$ whose Newton Jacobian, despite the one-sided
rectified edge law, remains a symmetric weighted graph Laplacian on the active subgraph. Both the
forward equilibrium and the adjoint design gradient therefore reduce to near-linear-time Laplacian
solves, via a smoothing homotopy that handles the rectified law's ill-conditioning. On Sioux Falls,
NLF matches Frank--Wolfe and finite-difference sensitivities, and toll design matches
the best scaled marginal-cost toll. Confirmed on a corpus of $96$ real irregular graphs up to
$6\times10^6$ arcs, NLF's wall-clock scales near-linearly while direct factorization scales
superlinearly and exhausts memory at large scale; NLF wins beyond about $10{,}000$ arcs. The
advantage is specific to poorly-separable networks (e.g., selfish routing); on near-planar road
networks, nested dissection is already near-optimal. We extend the framework to multicommodity logit
stochastic user equilibrium, where a block-diagonal preconditioner solves the coupled Newton system
in single- to low-double-digit iterations and the adjoint returns all toll gradients in one solve;
on Sioux Falls and Anaheim, destination-bundled design cuts total system travel time by
$7.7$--$13.1\%$. Code is available at \url{https://github.com/orenlivne/dnlf}.
}

\KEYWORDS{network design; traffic assignment; user equilibrium; bilevel optimization; nonlinear Laplacian
flow; algebraic multigrid; adjoint sensitivity; congestion pricing}

\maketitle

\section{Introduction}\label{sec:intro}
Given a road network with $m$ directed links and travel-time (latency) functions $t_a(f_a)$ that increase with
flow, the \emph{lower-level} user equilibrium (UE) assigns origin--destination demand so that no traveler can
lower their experienced cost by switching route (Wardrop's principle). The \emph{upper-level} \emph{network
design problem} chooses $k$ design variables $\tau$---link tolls in congestion pricing, capacity expansions in
the continuous network design problem (CNDP), or a demand table in OD calibration---to minimize a system
objective $F$, most commonly total system travel time (TSTT), subject to the induced equilibrium:
\begin{equation}\label{eq:bilevel}
\min_{\tau\in\mathcal{T}}\; F\big(f^\star(\tau)\big)
\qquad\text{s.t.}\qquad f^\star(\tau)\ \text{solves the UE at design }\tau .
\end{equation}
This bilevel program is the standard model for congestion pricing, capacity planning, and demand estimation.
It is nonconvex, nondifferentiable, and \emph{NP}-hard even with affine latencies~\citep{gairing2017}; second-best
tolling is \emph{NP}-hard as well~\citep{hoefer2008}. Practical methods therefore seek a local (KKT) stationary
point, and essentially all of them---sensitivity-analysis-based (SAB) descent~\citep{tobinfriesz1988,jp2007,chiou2005},
mathematical programs with equilibrium constraints, and metaheuristics---run an \emph{outer}
loop where each iteration solves the lower-level equilibrium and then a sensitivity (equilibrium derivative).

\subsection{Computational cost, and where it lives}
The design gradient itself is cheap in the number of design variables: since \citet{tobinfriesz1988}, $\nabla_\tau F$ is obtained by factorizing the equilibrium Jacobian \emph{once}
and back-substituting one right-hand side per design variable, so its cost is independent of $k$ (an adjoint /
implicit-function computation~\citep{jp2007,amos2017,blondel2022}). The bottleneck is that this
factorization and the lower-level solve that precedes it are direct sparse factorizations whose cost grows superlinearly (fill-dominated) in the active-path/subnetwork size, or a slowly converging Frank--Wolfe assignment. This
is why exact design methods in the literature stall near Sioux Falls scale ($76$ links) while origin-based
forward assignment routinely reaches $40,000$--$75,000$ links~\citep{bargera2002,dial2006}. The gap
between forward and design scalability is one to two orders of magnitude, and is purely a linear-algebra gap.

\subsection{Contribution}
We close that gap by replacing the superlinear inner factorization with a near-linear one for both the forward
equilibrium and the adjoint, without compromising accuracy. Our contributions are:
\begin{enumerate}[leftmargin=*]
\item \textbf{A Laplacian formulation of the directed equilibrium (\cref{sec:formulation}).} We write the
separable directed UE as a source-form nonlinear Laplacian flow (NLF) $B\rho(B^\top\phi-\tau)=d$ with a one-sided
(rectified) edge law, and show that the Newton Jacobian is a \emph{symmetric} graph Laplacian on the
active subgraph (\cref{prop:laplacian}). Orientation and one-sidedness do not break the Laplacian; they only
determine which arcs are active. Hence the near-linear Laplacian toolbox applies.
\item \textbf{A near-linear equilibrium solver robust to the dead zone (\cref{sec:solver}).} The rectified law
is nonsmooth: a link carries flow only once its potential drop exceeds the free-flow cost $t^0_a$, so the active
set---and the conditioning of the Jacobian---changes during a solve, defeating a naively frozen multigrid
hierarchy. We introduce a \emph{smoothing homotopy}: a softplus dead-zone width $\delta$ that keeps the
conductance strictly positive and the linearized system uniformly well conditioned, continued from a smooth
problem to the exact law, with one Algebraic Multigrid (AMG) setup per $\delta$-level and a final exact-law
polish. The number of setups is bounded independently of graph size.
\item \textbf{A near-linear adjoint and design loop (\cref{sec:design}).} The design gradient is one additional
Laplacian solve with the same operator; projected-gradient descent on it drives TSTT monotonically to the
stationary point.
\item \textbf{Validation (\cref{sec:results}).} On Sioux Falls NLF matches Frank--Wolfe to $10^{-11}$;
the adjoint matches finite differences to finite-difference accuracy; toll design matches the best
scaled marginal-cost (Pigouvian) toll to within near-stationarity. Setups per solve are bounded in graph size and the wall-clock scales near-linearly in
$m$, so design inherits the near-linear inner cost.
\end{enumerate}
\subsection{Scope: Irregular Networks}
The lower-level equilibrium \cref{eq:nlf} is the Wardrop equilibrium of a nonlinear congestion
game~\citep{rosenthal1973,roughgarden2002}, and the design problem \cref{eq:bilevel} is the optimal-tolling /
Stackelberg problem of reducing the price of anarchy~\citep{swamy2012,korilis1997}. This model describes selfish
routing not only in road traffic but in communication and overlay networks such as multipath and elastic-traffic
routing games in the Internet, data-center fabrics, and peer-to-peer overlays~\citep{orda1993,larroca2013}. The
distinction matters for scalability: road networks are near-planar, where a direct nested-dissection
factorization of the equilibrium Jacobian is already near-optimal. Communication and overlay topologies, by contrast, are large and \emph{poorly separable} (scale-free
degree, no planar embedding), so a direct factorization fills in superlinearly---exactly the regime in which a
near-linear Laplacian solver wins. Our scaling study is therefore on irregular networks; for the time we focus on establishing the near-linear advantage only here. The most literal instance is selfish
\emph{overlay} routing, where end hosts genuinely choose paths~\citep{qiu2003}, on Internet AS- and router-level
graphs that are provably scale-free~\citep{faloutsos1999}. Production traffic engineering
optimizes operator-set link weights or bandwidth allocations by linear programming and local
search~\citep{fortz2000}, not by pricing a selfish equilibrium, and packet-level congestion control is a distinct
(utility-maximization) equilibrium. Our contribution is thus methodological, a scalable solver for the well-established
equilibrium/design model on standard large irregular topologies, complementing rather than replacing
operator tools.

The construction reuses the NLF solver~\citep{nlf} and its near-linear inner engine,
Lean Algebraic Multigrid (LAMG$+$)~\citep{lamgplus} (approximate Cholesky (AC)~\citep{kyngsachdeva2016} is interchangeable and has a smaller hidden constant but is less robust here). We treat both the single-commodity
directed equilibrium (\crefrange{sec:formulation}{sec:results}) and its multicommodity logit stochastic-user-
equilibrium extension (\cref{sec:mc}), where a block-diagonal preconditioner keeps the inner solve
to a handful of iterations. Active-set deflation that would support a single hierarchy valid across all design steps (reducing setups from $\mathcal{O}(1)$-per-solve to $\mathcal{O}(1)$
total) is an open problem (\cref{sec:conclusion}).

\subsection{Related work}\label{sec:related}
\paragraph{Bilevel network design and sensitivity.}
CNDP and second-best tolling are bilevel/MPEC problems, nonconvex and \emph{NP}-hard~\citep{gairing2017,hoefer2008};
surveys~\citep{farahani2013} catalog SAB descent, MPEC, and metaheuristic methods, with second-best tolling
treated by \citet{lawphongpanich2004} and the economic theory of road pricing by \citet{yanghuang2005}.
Equilibrium sensitivity originates with \citet{tobinfriesz1988} and was sharpened by \citet{qiumagnanti1989}
and by Patriksson and co-authors~\citep{jp2007}, who observed that the sensitivity problem is itself a
linearized equilibrium solve.
Our adjoint \cref{eq:adjoint} is precisely that observation; the novelty here is not the $k$-independent gradient
but the \emph{near-linear} operator that computes it and the forward solve. The same bilevel problem is studied
in algorithmic game theory as optimal tolling and Stackelberg routing to reduce the price of anarchy of a
congestion game~\citep{roughgarden2002,swamy2012,korilis1997,cole2003}, and in communication networks as competitive /
selfish routing~\citep{orda1993,larroca2013}; that literature focuses on existence, bounds, and mechanism design
rather than on a scalable solver for the induced equilibrium, which is our concern. Recent differentiable-bilevel
methods
\citep{li2022,goyal2023} break the cold-resolve-per-step pattern with warm-started, truncated first-order inner
loops and unrolled/implicit differentiation, but use no multigrid and are demonstrated only at Sioux
Falls--Chicago-Sketch scale. Their defining component is a first-order inner equilibrium solve; we compare
head-to-head against a strong instance of it (FISTA on the same convex Beckmann energy) in \cref{sec:results}.

\paragraph{Near-linear Laplacian solvers and nonlinear flow.}
Nearly-linear-time solvers for symmetric diagonally dominant systems~\citep{kyngsachdeva2016,lamgplus} underpin
web-scale spectral graph computation but have not, to our knowledge, been used as the inner solve of a bilevel
traffic-design loop. The nonlinear Laplacian flow framework~\citep{nlf} unifies max-flow, congestion, and
min-delay routing as one monotone edge-law equation and supplies the chord-Newton machinery we build on;
the present work extends it from the undirected relaxation to the directed (rectified) equilibrium and to the
design (adjoint) problem.

\section{The directed equilibrium is a nonlinear Laplacian flow}\label{sec:formulation}
Let $B\in\R^{n\times m}$ be the node--arc incidence matrix of the directed network, $B_{\cdot a}=e_{t(a)}-e_{h(a)}$
for arc $a$ from tail $t(a)$ to head $h(a)$. Separable BPR latencies are $t_a(f)=t^0_a\big(1+\beta_a(f/\kappa_a)^{p_a}\big)$
for $f\ge 0$. With node potentials $\phi$ (multipliers of conservation $Bf=d$) and toll $\tau_a\ge0$, the
Karush--Kuhn--Tucker conditions of the Beckmann program $\min_{f\ge0,\,Bf=d}\sum_a\int_0^{f_a}(t_a(x)+\tau_a)\,dx$
give the \emph{rectified} edge law
\begin{equation}\label{eq:rho}
f_a=\rho_a(g_a-\tau_a),\qquad g_a:=(B^\top\phi)_a=\phi_{t(a)}-\phi_{h(a)},\qquad
\rho_a(u)=\begin{cases} t_a^{-1}(u), & u> t^0_a,\\[1pt] 0, & u\le t^0_a,\end{cases}
\end{equation}
so that conservation becomes the source-form nonlinear Laplacian flow
\begin{equation}\label{eq:nlf}
B\,\rho(B^\top\phi-\tau)=d .
\end{equation}
The law is monotone but \emph{one-sided}: unlike the odd law of the undirected Beckmann relaxation, $\rho_a$ has a
dead zone $u\le t^0_a$ in which the arc is unused. This dead zone is exactly what distinguishes the directed
equilibrium from its undirected relaxation.

\begin{proposition}\label{prop:laplacian}
For separable costs the Newton Jacobian of \cref{eq:nlf} is a symmetric, positive semidefinite weighted graph
Laplacian supported on the active arcs. Explicitly, with $\rho'_a\ge0$,
\[
J=B\,\mathrm{diag}(\rho')\,B^\top=\sum_{a}\rho'_a\,(e_{t(a)}-e_{h(a)})(e_{t(a)}-e_{h(a)})^\top ,
\quad \rho'_a=\tfrac{1}{t'_a(f_a)}>0 \text{ (active)},\ \rho'_a=0 \text{ (else)}.
\]
\end{proposition}
\begin{proof}{\it Proof.}
Differentiating \cref{eq:nlf} in $\phi$ gives $J=B\,\mathrm{diag}(\rho'(B^\top\phi-\tau))\,B^\top$. The rank-one
term $(e_{t(a)}-e_{h(a)})(e_{t(a)}-e_{h(a)})^\top$ is independent of the arc's orientation, and $\rho'_a\ge0$
because $t_a$ is increasing; hence $J\succeq0$ is a weighted Laplacian, with weight $\rho'_a=0$ precisely on
inactive (dead-zone) arcs. \qed
\end{proof}

\Cref{prop:laplacian} is the structural fact this paper rests on: directedness enters only through \emph{which}
arcs are active (a routing boundary), not through the type of the linear operator. Every linearized system is a
graph Laplacian, which can be solved fast. This is complete for the single-commodity
equilibrium (a general balanced demand, possibly multi-source/multi-sink). The multicommodity case
($f_a=\sum_k f_a^k$ with a cost of the total flow) yields a coupled \emph{block} system---per-commodity
Laplacians with a rank-one commodity coupling per arc---which a block-diagonal preconditioner still
solves in a handful of iterations; we develop this in \cref{sec:mc} (\cref{prop:mc}).

\section{A near-linear equilibrium solver}\label{sec:solver}
We solve \cref{eq:nlf} by damped chord-Newton on the frozen-linearization Jacobian $J$, delegating each
linearized solve to a near-linear Laplacian engine and globalizing with the convex Beckmann energy
$E(\phi)=\sum_a\Psi_a\big((B^\top\phi)_a-\tau_a\big)-d^\top\phi$, $\Psi_a'=\rho_a$, exactly as in the NLF
framework~\citep{nlf}. Two features of the directed problem require care.

\subsection{Ill-conditioning and the active set}
On inactive arcs $\rho'_a=0$, so $J$ is singular unless a floor is imposed; a tiny floor $\varepsilon\max_a\rho'_a$
with $\varepsilon=10^{-12}$ keeps $J$ connected without perturbing the Newton step, but drives the condition number
to $\kappa\sim\varepsilon^{-1}$. More importantly, as flow builds the active set changes: arcs cross the
free-flow threshold $t^0_a$, so the operator that an AMG hierarchy is built for is stale a few Newton
steps later. A hierarchy frozen across the whole solve stalls short of the equilibrium. (Conceivably, the hierarchy could be updated only locally, around active set changes; this is left for future work.)

\subsection{Smoothing homotopy}
We remove the dead-zone nonsmoothness by a homotopy in a width $\delta>0$. Replace the excess $e=g-t^0_a$ by
$\delta\,\mathrm{softplus}(e/\delta)$, which is smooth, strictly positive, and tends to $\max(e,0)$ as
$\delta\to0$; the resulting smoothed law $\rho_{a,\delta}$ has $\rho'_{a,\delta}=\sigma(e/\delta)/t'_a(f_a)>0$
\emph{everywhere} (where $\sigma$ is the logistic function), so $J$ is a full, uniformly well-conditioned
Laplacian with no dead zone. We continue $\delta$ geometrically with a fine ratio ($0.85$) from
$\delta_0=\tfrac12\bar t^0$ down to $\delta_L\approx8\times10^{-9}\bar t^0$, building one AMG hierarchy at the start
of each $\delta$-level and freezing it within the level. The fine ratio is what makes the solve robust: each level
is then a small, well-conditioned perturbation of the last, so the frozen hierarchy stays valid and a few
warm-started chord-Newton steps drive that level to the target tolerance. A short final polish on the exact law
\cref{eq:rho}, warm-started from the $\delta_L$ solution (already within $O(\delta_L)$ of the exact equilibrium),
recovers the exact rectified equilibrium (\cref{alg:solve}). A coarse schedule, or solving only the last level
tight, instead leaves each tight solve far from converged on the ill-conditioned activation Jacobian, where the
frozen hierarchy stalls short of machine precision. Because the number of $\delta$-levels is fixed and each is a
small perturbation, the total number of inner-engine setups (one build per $\delta$-level that requires a Newton
step) is bounded independently of graph size $m$; solving intermediate levels only loosely ($\varepsilon_{\mathrm{int}}$) is a faster variant that
reaches $\sim10^{-3}$, sufficient for design (\cref{sec:results}).

\paragraph{Robustness on hub-dominated graphs.} The loose-intermediate variant keeps every homotopy
level cheap and defers the single tight solve to the exact-law polish. On most graphs a frozen-hierarchy polish
suffices; on extreme hub graphs (dense web crawls, where a small densely-linked cluster concentrates the
smoothed conductance) the one-sided law drives the active-subgraph Laplacian near-singular---an isolated,
low-rank near-null mode (condition number ${\sim}10^{12}$; its eigenvector is essentially uniform over the
offending cluster, which we verified by inverse power iteration)---on which a frozen tight solve stalls short of
tolerance. Rebuilding the hierarchy adaptively during the polish, whenever the residual ceases to fall, clears
the stall. The corpus study (\cref{sec:corpus}) uses this loose-homotopy, adaptive-polish combination: it
converges every one of $96$ real graphs (median residual $8\times10^{-5}$; only the most hub-dominated
crawls stop at ${\sim}10^{-3}$ within budget), at the cost of a modestly larger, conditioning-dependent setup
count. A mode-deflating polish that would restore machine precision on those few graphs is future work.

We give a self-contained convergence guarantee for the
smoothed level solve, so the paper does not depend on external convergence theory.

\begin{proposition}[global convergence of the smoothed level solve]\label{prop:conv}
Fix $\delta>0$ and tolls $\tau$. The smoothed Beckmann energy
$E_\delta(\phi)=\sum_a\Psi_{a,\delta}\big((B^\top\phi)_a-\tau_a\big)-d^\top\phi$, with
$\Psi_{a,\delta}'=\rho_{a,\delta}$, is convex, and strictly convex and coercive on the quotient
$\R^n/\langle\mathbf1\rangle$ whenever $\sum_a d_a=0$, the graph is (weakly) connected, and $d$ is
\emph{strictly routable} (interior to the cone of demands realizable by strictly positive arc flows---the
feasibility a Wardrop equilibrium presumes). Its unique minimizer (modulo an
additive constant) is the smoothed equilibrium $B\rho_\delta(B^\top\phi-\tau)=d$. The damped chord-Newton
iteration $\phi\leftarrow\phi+s\,\delta\phi$, $\delta\phi=-J_\delta^{-1}\nabla E_\delta$ with $J_\delta$ frozen
across the level and $s$ from Armijo backtracking, produces a monotonically decreasing energy sequence that
converges to that minimizer.
\end{proposition}
\begin{proof}{\it Proof.}
$\rho_{a,\delta}$ is nondecreasing (its derivative $\rho'_{a,\delta}=\sigma(e/\delta)/t'_a(f_a)>0$), so each
$\Psi_{a,\delta}$ is convex and $E_\delta$ is convex with Hessian $J_\delta=B\,\mathrm{diag}(\rho'_\delta)\,B^\top$.
Because the smoothed law has \emph{no dead zone}, $\rho'_{a,\delta}>0$ on \emph{every} arc, so $J_\delta$ is a
connected weighted graph Laplacian, positive definite on $\mathbf1^\perp$, which gives strict convexity of
$E_\delta$ on the quotient. Coercivity is a separate condition: the one-sided smoothed law saturates
($\rho_{a,\delta}\to0$ and $\Psi_{a,\delta}$ bounded as the arc excess $\to-\infty$), so $\sum_a\Psi_{a,\delta}$
stays bounded only along directions $v\perp\mathbf1$ with $B^\top v\le0$ (all arc drops non-increasing); on such
a direction the linear term $-d^\top\phi$ dominates and $E_\delta\to+\infty$ \emph{precisely because} $d$ is
strictly routable, i.e.\ $d^\top v<0$ for every nonzero such $v$ (cone duality with the nonnegative-flow
feasibility cone). Strict convexity together with coercivity yields a unique minimizer on the quotient,
characterized by $\nabla E_\delta=B\rho_\delta(B^\top\phi-\tau)-d=0$. For the iteration, $J_\delta\succ0$ on $\mathbf1^\perp$ makes
$\delta\phi$ a descent direction ($\nabla E_\delta^\top\delta\phi=-\nabla E_\delta^\top J_\delta^{-1}\nabla
E_\delta<0$), and Armijo backtracking on the convex, coercive, smooth $E_\delta$ gives sufficient decrease at each
step; the standard damped modified-Newton argument for a fixed positive-definite metric then yields convergence
to the unique minimizer. \qed
\end{proof}
\Cref{prop:conv} covers each smoothed level; the homotopy is a continuation of these strictly-convex problems
toward $\delta\to0$, and the polish is a warm-started solve of the exact (piecewise-smooth, still convex) energy. The main solve tightens \emph{every} level to the target tolerance $\varepsilon_{\mathrm{tol}}$, which the fine schedule makes cheap (each level a small perturbation). For \emph{design}, where $10^{-3}$ suffices, a loose-intermediate variant instead solves each intermediate level ($\ell<L$) only to $\varepsilon_{\mathrm{int}}\approx3\times10^{-2}$ (a handful of chord-Newton steps): by the nested-iteration principle its solution need only warm-start the next level. Over-solving a level one is about to leave is wasted, while under-solving is absorbed by the next level and the polish, so the loose-variant work is insensitive to $\varepsilon_{\mathrm{int}}$ over more than a decade, and looser tolerances are cheaper.

\begin{algorithm}
\caption{Near-linear directed-UE solve (cold start). A \emph{fine} geometric $\delta$-schedule (ratio $0.85$, from $\delta_0=\tfrac12\bar t^0$ down to $\delta_L\approx8\times10^{-9}\bar t^0$) makes each level a small, well-conditioned perturbation of the last, so solving \emph{every} level to the target tolerance $\varepsilon_{\mathrm{tol}}$ ($10^{-9}$ in our runs) reaches machine precision without stalling. A loose-intermediate variant ($\varepsilon_{\mathrm{int}}=3\times10^{-2}$ at intermediate levels) reaches $\sim10^{-3}$ faster, which is all design requires (\cref{sec:results}).}\label{alg:solve}
\begin{algorithmic}[1]
\State $\phi\gets 0$;\quad choose fine geometric schedule $\delta_0>\dots>\delta_L$
\For{$\ell=0,\dots,L$} \Comment{smoothing homotopy: one hierarchy build per level}
  \State build AMG hierarchy for $J_\delta$ at $\delta=\delta_\ell$; run chord-Newton on
  $B\rho_{\delta_\ell}(B^\top\phi-\tau)=d$ to $\varepsilon_{\mathrm{tol}}$, warm-started from level $\ell-1$
  (a few steps, as the level is a small perturbation); hierarchy \textbf{frozen} within the level
\EndFor
\State \textbf{polish:} chord-Newton on the exact law $B\rho(B^\top\phi-\tau)=d$ to $\varepsilon_{\mathrm{tol}}$, warm-started from $\phi$
(within $O(\delta_L)$ of the exact equilibrium, so a few steps)
\State \Return $\phi$, arc flows $f_a=\rho_a((B^\top\phi)_a-\tau_a)$
\end{algorithmic}
\end{algorithm}

\section{Bilevel design by a near-linear adjoint}\label{sec:design}
We minimize $F=\mathrm{TSTT}(f)=\sum_a t_a(f_a)f_a$ over tolls $\tau\ge0$, where $f_a=\rho_a((B^\top\phi)_a-\tau_a)$
at the equilibrium $\phi=\phi^\star(\tau)$.

\begin{proposition}[near-linear adjoint gradient]\label{prop:adjoint}
At a differentiable equilibrium with active-arc conductances $\rho'>0$,
\begin{equation}\label{eq:adjoint}
\nabla_\tau F=\rho'\odot\big(B^\top\lambda-m_c\big),\qquad J\lambda=B\,(m_c\odot\rho'),
\end{equation}
where $m_{c,a}=t_a(f_a)+f_a t'_a(f_a)$ is the marginal cost and $J=B\,\mathrm{diag}(\rho')\,B^\top$ is the
equilibrium Jacobian of \cref{prop:laplacian}. The gradient with respect to all $k$ tolls is thus obtained from a
single additional solve with the operator $J$.
\end{proposition}
\begin{proof}{\it Proof.}
Write $g=B^\top\phi-\tau$, so $f=\rho(g)$ and $F(\tau)=\sum_a c_a(f_a)$ with $c_a(f)=t_a(f)f$, $c_a'=m_{c,a}$.
Differentiating $F$ in $\tau_b$, $\partial_{\tau_b}F=\sum_a m_{c,a}\rho'_a(\partial_{\tau_b}g_a)$ with
$\partial_{\tau_b}g_a=(B^\top\phi_{,b})_a-\delta_{ab}$, where $\phi_{,b}=\partial\phi^\star/\partial\tau_b$.
Implicitly differentiating the equilibrium $B\rho(B^\top\phi-\tau)=d$ gives
$J\,\phi_{,b}=B\,\mathrm{diag}(\rho')\,e_b=\rho'_b\,B e_b$. Hence, with $w:=m_c\odot\rho'$,
$\partial_{\tau_b}F=w^\top(B^\top\phi_{,b})-m_{c,b}\rho'_b=(Bw)^\top\phi_{,b}-m_{c,b}\rho'_b
=\rho'_b\,(Bw)^\top J^{-1}(Be_b)-m_{c,b}\rho'_b$. Defining the adjoint $\lambda:=J^{-1}(Bw)$ (i.e.\ $J\lambda=Bw$),
symmetry of $J$ gives $(Bw)^\top J^{-1}(Be_b)=\lambda^\top(Be_b)=(B^\top\lambda)_b$, so
$\partial_{\tau_b}F=\rho'_b\big((B^\top\lambda)_b-m_{c,b}\big)$, which is \cref{eq:adjoint}. The single solve
$J\lambda=Bw$ yields the whole gradient. \qed
\end{proof}
This recovers the classical $k$-independence of equilibrium sensitivity~\citep{tobinfriesz1988,jp2007} but at
near-linear rather than superlinear (fill-dominated) cost. On the exact rectified law $J$ is singular off the active subgraph
(inactive arcs have $\rho'=0$, isolating their nodes); \cref{eq:adjoint} is therefore solved on the active-arc
node support (equivalently, with an infinitesimal conductance floor). The gradient is otherwise insensitive to
the floor---a floor of $10^{-12}$ reproduces central finite differences to finite-difference accuracy, whereas
$10^{-6}$ biases it by $5\%$. Projected-gradient descent
$\tau\gets\max(\tau-\eta\,\nabla_\tau F,0)$ with a backtracking line search on $F$, where each trial requires an exact
equilibrium solve by \cref{alg:solve}, yields a monotone design method (\cref{alg:design}).

\begin{algorithm}
\caption{Bilevel toll design}\label{alg:design}
\begin{algorithmic}[1]
\State $\tau\gets0$;\quad $(\phi,f)\gets$ \Call{Solve}{$\tau$} \Comment{\cref{alg:solve}}
\For{$k=1,2,\dots$ until stationary}
  \State $g\gets\nabla_\tau F$ from \cref{eq:adjoint};\quad $\eta\gets\eta_0$
  \Repeat \Comment{backtracking on the exact objective}
    \State $\tau'\gets\max(\tau-\eta g,0)$; $(\phi',f')\gets$ \Call{Solve}{$\tau'$}; $\eta\gets\eta/2$
  \Until{$F(f')<F(f)$}
  \State $(\tau,\phi,f)\gets(\tau',\phi',f')$
\EndFor
\end{algorithmic}
\end{algorithm}

\section{Numerical results}\label{sec:results}
We refer to our directed-equilibrium solver (\cref{alg:solve}, a smoothing-homotopy continuation with a near-linear inner engine) as NLF throughout.
We use the Sioux Falls benchmark ($n=24$, $m=76$) and size-scaled grid networks. The inner engine is
LAMG$+$~\citep{lamgplus} by default; AC~\citep{kyngsachdeva2016} is interchangeable, tracking it within
${\approx}1.5\times$ and fitting the same near-linear scaling (the direct-baseline head-to-head in
\cref{tab:scaling} times AC).

\subsection{Correctness of the Equilibrium}
On a congested Sioux Falls instance ($29$ active arcs, flow split across paths) \cref{alg:solve} matches an
independent Frank--Wolfe assignment to a relative flow difference of $4$--$9\times10^{-11}$ across origin--
destination pairs, i.e.\ to Frank--Wolfe's own accuracy. The number of inner-engine setups is ${\approx}30$
here---one AMG build per $\delta$-level that requires a Newton step, fewer than the full schedule because easy
late levels are already converged---rising to ${\approx}100$ on the stiffer aggregate-demand design (\cref{sec:design})
and size-scaled solves (\cref{tab:scaling}). In every case it is bounded independently of graph size.

\subsection{Correctness of the Adjoint}
On the same congested instance the adjoint gradient \cref{eq:adjoint} matches central finite differences of TSTT
to a maximum relative error of $2.6\times10^{-3}$ over all active arcs (limited by the finite-difference step and
equilibrium tolerance, not by the adjoint). The tiny conductance floor $\varepsilon=10^{-12}$ is essential: a
larger floor ($10^{-6}$) biases the adjoint to a $5\%$ error.

\subsection{Design Optimization}
Projected-gradient toll design (\cref{alg:design}) reduces TSTT monotonically from $9.633\times10^5$ to
$9.137\times10^5$, a $5.15\%$ reduction over $35$ accepted steps, with every equilibrium solved exactly
(relative flow error $\sim10^{-9}$). This matches a scaled marginal-cost (Pigouvian) toll sweep, which bottoms out at $5.12\%$; the gradient
attains a marginally lower TSTT than the best scaled Pigouvian toll, consistent with near-stationarity. Solving every equilibrium only to a loose $10^{-3}$ tolerance reaches the \emph{same} optimum (TSTT within
$0.004\%$, tolls within $\|\Delta\tau\|=0.13$), confirming that the design gradient is insensitive to
intermediate solve accuracy---so the faster loose-intermediate continuation costs nothing in design
quality. The residual gap reflects where the loose tolerance was applied, not where it was measured: it fixes
the accepted $\tau$ trajectory itself, so tightening only the \emph{final} equilibrium evaluation to
$\varepsilon_{\mathrm{tol}}$ would sharpen the reported TSTT without moving $\tau$, and closing the gap in $\tau$
would instead require a design-loop polish---a few tight-tolerance steps from the loose optimum, mirroring
\cref{alg:solve}'s polish stage---which we expect to shrink it only marginally, since the loose run already sits
within the $\sim10^{-6}$ second-order neighborhood of stationarity. The reduction is modest because a single origin--destination pair admits little rerouting; the design problem is more involved for the
multicommodity instances of \cref{sec:mc}.

\paragraph{Design at scale.} Exact sensitivity-analysis (SAB) design factorizes the equilibrium Jacobian at
every step (superlinearly, fill-dominated). The reported literature~\citep{tobinfriesz1988,jp2007,chiou2005} caps
this near ${\sim}10^2$ links, but the operative modern bound is the memory wall of the fill itself: even the fair
CHOLMOD$+$METIS factorization we measure in \cref{sec:results} exhausts RAM at $m{\approx}6.4\times10^5$. The
question is whether the
\emph{full} design loop of \cref{alg:design}---not merely one gradient---runs at metropolitan-communication
scale. We run it to convergence on the \texttt{p2p-Gnutella31} overlay ($n=62{,}561$, $m=2.96\times10^5$; $324\times$
Anaheim's link count), a graph in the paper's selfish-overlay-routing regime, at a demand calibrated to
heavy congestion (peak volume/capacity ${\approx}10$). Projected-gradient tolling takes $20$ accepted steps to
a monotone $0.56\%$ TSTT reduction; each step is \emph{one} adjoint---returning the gradient with respect to
\emph{all} $2.96\times10^5$ tolls in ${\approx}0.1$--$0.4$~s via a single near-linear Laplacian solve
(\cref{prop:adjoint})---plus \emph{one} warm equilibrium re-solve at ${\approx}10$--$30$~s, for ${\approx}20$~min
total including the cold solve. Each equilibrium is solved to the design-grade $10^{-3}$ tolerance (the achievable
residual on this hub-dominated overlay, \cref{sec:solver}); the loose-vs-tight insensitivity established on Sioux
Falls (final TSTT within $0.004\%$, \cref{sec:design}) is two orders below the $0.56\%$ reduction, so the
reduction is not solve noise. The two operations an SAB step performs by direct factorization are here both
near-linear, so a design iteration at $3\times10^5$ links costs seconds. The single sub-second adjoint scales
further still: on the $1.22$-million-arc CAIDA router graph one adjoint returns all $1.22\times10^6$ toll
gradients in $0.9$~s. As with the single-OD Sioux Falls case ($5.15\%$), the reduction here is modest because a
single fungible commodity admits limited rerouting; the larger, model-calibrated reductions ($7.7$--$13.1\%$)
come from the multicommodity design of \cref{sec:mc}. The point is that the design \emph{loop}, unchanged, runs
two-to-three orders of magnitude beyond that literature-reported SAB ceiling; we do not run an SAB outer method
here, so this is a linear-algebra-kernel comparison (near-linear vs.\ superlinear per step), not a full
head-to-head.

\subsection{Widening Advantage on Size-Scaled Networks}
\begin{figure}\centering\includegraphics[width=.62\linewidth]{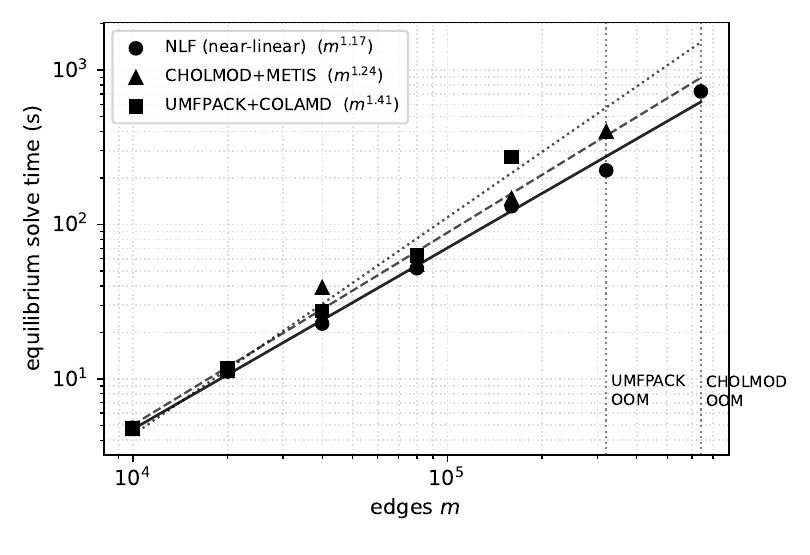}
\caption{Equilibrium solve time vs.\ edge count on size-scaled irregular congested networks: near-linear NLF
($m^{1.17}$) vs.\ the two direct factorizations of the SPD Laplacian---UMFPACK/COLAMD ($m^{1.41}$) and the fair,
stronger CHOLMOD$+$METIS ($m^{1.24}$)---each of which exhausts memory (dotted walls) where NLF continues
(\cref{tab:scaling}).}\label{fig:scaling}\end{figure}

On size-scaled irregular (poorly-separable) congested networks the fine-continuation solve reaches a $10^{-9}$
equilibrium residual with a wall-clock that scales near-linearly, $t\propto m^{1.17}$ (\cref{tab:scaling},
\cref{fig:scaling}). We compare against two direct factorizations of the pinned Laplacian $J$, each run
under the identical continuation with the same frozen-per-level discipline as the multigrid hierarchy. The first
is the unsymmetric UMFPACK/COLAMD LU used by the sensitivity-analysis incumbents; because \cref{prop:laplacian}
makes $J$ symmetric positive definite, we also run the fair, stronger direct incumbent---a CHOLMOD
supernodal Cholesky under a METIS nested-dissection ordering. Both are superlinear: UMFPACK fits $m^{1.41}$, and
CHOLMOD$+$METIS $m^{1.24}$ overall ($m^{1.43}$ once the factorization dominates, $m\ge8\times10^4$). The
nested-dissection Cholesky is the stronger direct solver---faster than UMFPACK at all but one (anomalous,
$m{=}4\times10^4$) size ($147$ vs.\ $273$~s at $m{=}1.6\times10^5$) and reaching twice as far before its memory
wall---yet NLF is faster than both beyond the smallest, setup-dominated point (where the
three agree to within ${\approx}2\%$); the margin over the fair baseline is $1.12\times$ at $m{=}1.6\times10^5$ and
$1.79\times$ at $m{=}3.2\times10^5$ (a single run; a 3-seed synthetic re-timing gives exponent range $[1.06,1.23]$,
so the largest-$m$ point margin is noisy), so the decisive evidence is the exponent gap---near-linear
vs.\ $m^{1.43}$---and the memory wall, not the point margin. Both direct solvers exhaust RAM where NLF
does not: UMFPACK at $m{\approx}3.2\times10^5$ and CHOLMOD$+$METIS at $m{\approx}6.4\times10^5$, while NLF completes $m{=}6.4\times10^5$ in
${\approx}730$~s and scales to $6\times10^6$ arcs on the corpus (\cref{sec:corpus}). The near-linear-vs.-superlinear
separation and the memory wall are therefore properties of the fill on these weak-separator graphs, not artifacts
of the COLAMD ordering: the fair nested-dissection Cholesky shifts the wall out by one size doubling but does not
remove it.
The near-linear exponent is inherited from the inner solve, not the outer iteration: the total chord-Newton step count
(${\approx}1600$), inner-engine setups (${\approx}100$, one AMG build per fine $\delta$-level), and per-step Jacobian assembly are
all graph-size-independent. Across
three random-graph seeds the runtime is $\approx O(m^{1.10})$, consistent with the $96$-graph corpus fit $t\propto m^{1.10}$ (\cref{sec:corpus}). We observed a run-to-run spread reflecting single-machine memory-bandwidth variance at the largest sizes, so
the exponent is a wall-clock measurement rather than a complexity constant at these scales. The two graph Laplacian engines are
interchangeable; we use LAMG$+$ by default for its robustness on large graph instances.

\subsection{Corpus Scaling}\label{sec:corpus}
To confirm the near-linear exponent is a property of the method and not of the one size-scaled family, we time
the equilibrium solve across a topology-diverse corpus of $96$ real irregular graphs from the
SuiteSparse/SNAP, LAW, DIMACS10, and Newman collections---autonomous-system, peer-to-peer, web-crawl,
citation, collaboration, email, signed-social, and machine-learning $k$-nearest-neighbour graphs---spanning
$1.1\times10^4$ to $6.0\times10^6$ arcs ($2.74$ decades). Timing was serial and uncontended (single run;
build-net seed fixed). Every instance reaches a relative residual below $10^{-2}$ within a fixed per-graph
budget (median $7.3\times10^{-5}$, with the inner-engine setup count in $[47,330]$; that
count correlates only weakly with size (log--log Pearson $r=0.20$), so it is driven by conditioning, not $m$).
The full-corpus wall-clock fits $t\propto m^{1.10}$ (OLS on log--log; $95\%$ bootstrap CI $[1.02,1.20]$,
$R^2=0.85$)---near-linear, mildly super-linear. Restricting to the $m\ge10^5$ subset ($56$ graphs) gives
$t\propto m^{0.97}$. This corpus power law is descriptive, not a complexity proof: at a fixed size the solve
time varies several-fold with conditioning (a hub-dominated web crawl can cost several times a same-size
collaboration graph), which broadens the scatter, and the six instances with residual above $10^{-3}$ are the most hub-dominated crawls, whose one-sided law induces a stiff near-null Jacobian mode (\cref{sec:solver}).

\begin{figure}\centering\includegraphics[width=.6\linewidth]{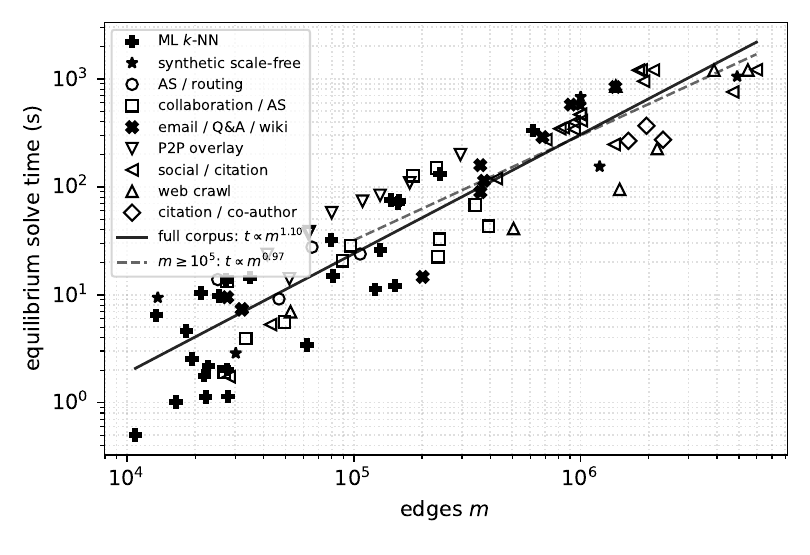}
\caption{Equilibrium solve time vs.\ edge count across a topology-diverse corpus of
$96$ real irregular graphs (SuiteSparse/SNAP, LAW, DIMACS10, Newman; autonomous-system, peer-to-peer,
web-crawl, citation, collaboration, email, signed-social, and machine-learning $k$-NN families) spanning
$1.1\times10^4$ to $6.0\times10^6$ arcs ($2.74$ decades). Full-corpus wall-clock fits $t\propto m^{1.10}$
($95\%$ bootstrap CI $[1.02,1.20]$, $R^2=0.85$); the dashed line is the $m\ge10^5$ subset ($m^{0.97}$). Both are
descriptive least-squares fits, not a complexity bound: an $\Omega(m)$ task cannot be asymptotically sub-linear,
so neither exponent should be read as literal sub-linear complexity.
Inner-engine setup count is $[47,330]$, weakly size-correlated ($r=0.20$). Residual median $7.3\times10^{-5}$,
max $2.7\times10^{-3}$---a descriptive near-linear trend across real graphs of every family, not a complexity
proof (\cref{sec:results}).}\label{fig:corpus}\end{figure}

\begin{table}[t]\centering
\caption{Equilibrium solve time (s) on size-scaled irregular congested networks (random degree-5 graphs), one
clean same-run head-to-head on an Apple M5 Pro; every completed solve reaches a $10^{-9}$ residual. The
near-linear NLF engine (approximate Cholesky; the default LAMG$+$ tracks it within ${\approx}1.5\times$) against
the two direct factorizations of the pinned Laplacian $J$: the unsymmetric UMFPACK/COLAMD LU, and the fair,
stronger CHOLMOD supernodal Cholesky under a METIS nested-dissection ordering (\cref{prop:laplacian} makes $J$
SPD). NLF fits $m^{1.17}$ and completes throughout; UMFPACK $m^{1.41}$, out of memory (\emph{OOM}) at
$m{\approx}3.2\times10^5$; CHOLMOD$+$METIS $m^{1.24}$ overall ($m^{1.43}$ for $m\ge8\times10^4$), reaching twice as
far before \emph{OOM} at $m{\approx}6.4\times10^5$. The fair direct baseline is superlinear and hits a memory wall
where NLF does not.}
\label{tab:scaling}
\begin{tabular}{rrrrr}\toprule
$n$ & $m$ & NLF & UMFPACK & CHOLMOD\\
    &     & (near-linear) & $+$COLAMD & $+$METIS\\\midrule
$1{,}000$  & $9{,}964$   & $4.82$   & $4.80$     & $4.74$\\
$2{,}000$  & $19{,}946$  & $11.16$  & $11.68$    & $11.29$\\
$4{,}000$  & $39{,}952$  & $22.80$  & $27.45$    & $39.03$\\
$8{,}000$  & $79{,}936$  & $52.04$  & $63.12$    & $54.96$\\
$16{,}000$ & $159{,}954$ & $131.32$ & $273.26$   & $147.07$\\
$32{,}000$ & $319{,}952$ & $224.10$ & \emph{OOM} & $400.21$\\
$64{,}000$ & $639{,}950$ & $727.01$ & \emph{OOM} & \emph{OOM}\\\bottomrule
\end{tabular}
\end{table}
Bilevel toll design (\cref{alg:design}) therefore inherits a near-linear per-step cost on large irregular
networks, in contrast with the superlinear per-step factorization of the sensitivity-analysis incumbents. On
near-planar road networks this advantage does not appear at practical sizes---nested dissection is near-optimal
there---which is why we frame the advantage on the communication-network regime.

\subsection{Comparison with Differentiable-Bilevel (First-Order) Solvers}
The learning-based approach to Stackelberg congestion design~\citep{li2022,goyal2023} treats the lower-level
equilibrium as a differentiable layer: it is solved by a first-order scheme (unrolled imitative-logit dynamics;
entropic mirror descent) and differentiated by unrolling or implicit differentiation. Their released code is
toy-scale and does not run on the $10^4$--$10^5$-node irregular graphs here, so we reproduce the defining
component---a first-order inner equilibrium solve---in the same environment and on the same instances. To
isolate the inner solver, both methods minimize the identical convex Beckmann energy from the same cold
start; only the inner iteration differs. For the first-order inner we use FISTA (accelerated proximal gradient
with backtracking line search)---a strong, well-tuned member of the first-order family, and faster than
plain mirror descent---so the comparison is not a strawman. The results are in \Cref{tab:baseline}. Our
Newton inner reaches relative residual $10^{-9}$ in under two minutes on every instance; FISTA, given a $300$-second
budget on every instance, never reaches the $10^{-6}$ target. Its final residual is governed by conditioning, not
size: it reaches ${\sim}10^{-4}$--$10^{-5}$ on the well-conditioned synthetic family (\cref{tab:baseline}) but only
$2.4\times10^{-3}$ to $5.2\times10^{-2}$ on the stiffer real-topology instances. It approaches the same
solution in flow but never to solve accuracy. The obstruction is fundamental, not a tuning artifact: heavy
congestion makes the Beckmann Hessian severely ill-conditioned, and an accelerated first-order method still needs
$\Theta(\sqrt{\kappa})$ iterations, so on the largest real instance (\texttt{as-caida}, $m=1.07\times10^5$)
$300$\,s of FISTA reaches only $5.2\times10^{-2}$---seven orders short of the Newton inner's $10^{-9}$. A first-order inner therefore has no fast, size-independent convergence on stiff
equilibria, whereas the Newton inner does---which is why these methods are demonstrated only at small
scale, and why replacing their inner solve is novel.

\begin{table}[t]\centering
\caption{Inner-solver head-to-head on the identical convex equilibrium, same cold start. Ours (Newton $+$
AC, fine continuation) reaching relative residual $10^{-9}$; FISTA (accelerated
first-order---the differentiable-bilevel inner) targeting $10^{-6}$ but capped at $300$\,s, which it hits on
every instance, reaching only the residual shown.}
\label{tab:baseline}
\begin{tabular}{lrrrrr}\toprule
instance & $n$ & $m$ & ours (s) & FISTA (s) & FISTA relres\\\midrule
\texttt{synthetic}      & $1{,}000$  & $9{,}964$   & $3.9$  & $300$ & $1.2\times10^{-4}$\\
\texttt{synthetic}      & $2{,}000$  & $19{,}946$  & $9.8$ & $300$ & $2.4\times10^{-5}$\\
\texttt{synthetic}      & $4{,}000$  & $39{,}952$  & $20.0$ & $300$ & $1.0\times10^{-5}$\\
\texttt{p2p-Gnutella08} & $6{,}299$  & $41{,}552$  & $29.6$ & $300$ & $2.4\times10^{-3}$\\
\texttt{Oregon-1}       & $11{,}174$ & $46{,}818$  & $50.5$ & $300$ & $1.6\times10^{-2}$\\
\texttt{as-caida}       & $26{,}475$ & $106{,}762$ & $82.9$ & $300$ & $5.2\times10^{-2}$\\
\end{tabular}
\end{table}

\subsection{Reproducibility}
All code, unit tests, and reproduction drivers are available at \url{https://github.com/orenlivne/dnlf}; the
repository regenerates every table and figure in this paper---the widening advantage (\cref{tab:scaling},
\cref{fig:scaling}), the corpus scaling (\cref{fig:corpus}), the first-order head-to-head
(\cref{tab:baseline}), and the multicommodity tables (\cref{tab:mc,tab:mcdesign,tab:mcreal})---and unit-tests
every algorithm component, including \cref{prop:laplacian,prop:conv,prop:adjoint,prop:mc} and the OD-matrix
loader. All timings reported in this paper were measured on an Apple M5 Pro (18 cores, 48\,GB RAM) under
macOS~26.5. The test networks are the TNTP Sioux Falls and Anaheim instances with their published
OD matrices (shipped with the code) and public Internet AS / P2P-overlay graphs (e.g.\ \texttt{as-caida},
\texttt{Oregon-1}, \texttt{p2p-Gnutella}) from the SuiteSparse/SNAP collection.
\Cref{tab:repro} pins every solver parameter to a symbol and a repository flag. The synthetic instances (\cref{tab:scaling,tab:baseline,tab:mcdesign})
use random degree-$5$ graphs and a demand of $\lceil n/8\rceil$ random source/sink pairs scaled to a fixed
total, all under the fixed seed of \cref{tab:repro}; each corpus instance places the same synthetic demand and
BPR parameters on the real topology (so \cref{fig:corpus} times a fixed, documented congestion problem, not an
ad-hoc one). Because approximate Cholesky is randomized, reported iteration/setup counts are from that fixed
seed; the repository reproduces them exactly and reports run-to-run spread.

\begin{table}[t]\centering
\caption{Reproducibility: solver parameters and their repository flags. Accurate mode ($\varepsilon_{\mathrm{int}}$
disabled) is used for the correctness and design results (\crefrange{sec:design}{sec:results}); the loose-homotopy,
adaptive-polish mode for the corpus (\cref{fig:corpus}) and the design-at-scale run.}
\label{tab:repro}\small
\begin{tabular}{llll}\toprule
symbol & meaning & value & repo flag\\\midrule
$\varepsilon_{\mathrm{tol}}$ & final/accurate tolerance & $10^{-9}$ & \texttt{tol}\\
$\varepsilon_{\mathrm{int}}$ & loose intermediate tolerance & $3\times10^{-2}$, $\le6$ steps & \texttt{itol}, \texttt{inmax}\\
$\delta_k$ & $\delta$-schedule (ratio, count) & $\tfrac12\bar t^0\,0.85^{k-1}$, $k{\le}111$ & \texttt{dfracs}\\
$\varepsilon$ & relative conductance floor & $10^{-12}$ & (fixed)\\
$\varepsilon_{\mathrm{amg}}$ & inner AMG/PCG tolerance & $5\times10^{-2}$ & \texttt{eta}\\
--- & loose homotopy, adaptive polish & on & \texttt{tight\_last=false}\\
--- & backend (\cref{tab:scaling,tab:baseline}) & LAMG$+$/AC/LU/CHOLMOD & \texttt{inner}\\
$\gamma$ & logit dispersion (target) & $0.1$; $0.15$; $2,5$ (roads) & \texttt{gamma}\\
$\gamma_0$ & $\gamma$-continuation from & $2.0$ ($\times\tfrac12$; tol $10^{-8}$) & \texttt{gamma0}\\
$\eta_0$ & design step; $\le20$, $\times\tfrac12$ & $0.5\,\bar\tau_{\mathrm{Pig}}/\|g\|_\infty$ & \texttt{design\_step}\\
seed & graph/demand RNG & $1$ & \texttt{MersenneTwister}\\
\bottomrule
\end{tabular}
\end{table}

\section{Multicommodity logit stochastic user equilibrium and design}\label{sec:mc}
The single-commodity solver of \cref{sec:solver} routes a general balanced demand as one fungible flow.
Realistic congestion pricing is inherently multicommodity: each origin--destination (OD) pair routes its
own flow over the shared congested network, and tolls are designed against that coupled equilibrium. We extend
the framework to the multicommodity \emph{logit stochastic user equilibrium} (SUE)~\citep{fisk1980,daganzo1977},
in which route choice has a dispersion $\gamma>0$---a calibrated behavioural parameter, not a numerical
smoothing. The same near-linear machinery carries over: the multicommodity Newton system is a coupled
block-Laplacian that a block-diagonal preconditioner solves in a handful of iterations, and the design
adjoint again returns $\nabla_\tau\mathrm{TSTT}$ for all tolls in a single solve.

\subsection{Formulation}
With $K$ commodities, per-commodity arc flows $f^k\ge0$, total flow $f_a=\sum_k f^k_a$, and the shared cost
$t_a(f_a)$, the entropic-regularized Beckmann program is
\begin{equation}\label{eq:mcbeck}
  \min_{f^k\ge0}\ \sum_a T_a(f_a)+\gamma\sum_{a,k}f^k_a\bigl(\log f^k_a-1\bigr)
  \quad\text{s.t.}\quad B f^k=d^k,\quad k=1,\dots,K,
\end{equation}
with $T_a'=t_a$. Its stationarity conditions give the logit assignment
$f^k_a=\exp\!\bigl((g^k_a-t_a(f_a))/\gamma\bigr)$ with $g^k_a=(B^\top\phi^k)_a$: a per-arc softmax over commodities
whose total $f_a$ solves a monotone scalar fixed point $\log f_a=\mathrm{logsumexp}_k(g^k_a/\gamma)-t_a(f_a)/\gamma$.
As $\gamma\to0$ the model tends to deterministic user equilibrium; we solve at a fixed, calibrated $\gamma$.

\begin{proposition}[multicommodity Newton system: a coupled block Laplacian]\label{prop:mc}
At a logit equilibrium the reduced Newton Jacobian in the stacked potentials $\Phi$ is
\begin{equation}\label{eq:mcjac}
  J=\underbrace{\tfrac1\gamma\,\mathrm{blkdiag}_k\!\bigl(B\,\mathrm{diag}(f^k)\,B^\top\bigr)}_{K\ \text{per-commodity Laplacians}}
   -\tfrac1{\gamma^2}\sum_a c_a\,(\mathbf f_a \mathbf f_a^\top)\otimes b_a b_a^\top,
\end{equation}
where $\Phi=[\phi^1;\dots;\phi^K]$, $b_a=Be_a$, $\mathbf f_a=(f^1_a,\dots,f^K_a)^\top$ (the per-commodity vector; the scalar total is $f_a=\sum_k f^k_a$), and $c_a=t'_a/(1+t'_a f_a/\gamma)$. Each diagonal block is a symmetric weighted graph Laplacian;
the coupling is symmetric positive semidefinite and rank one per arc. For $K=1$, \cref{eq:mcjac} reduces, as
$\gamma\to0$, to the single-commodity active Laplacian $B\,\mathrm{diag}(1/t'_a)\,B^\top$ of \cref{prop:laplacian}.
\end{proposition}
\begin{proof}{\it Proof.}
The equilibrium is $R^k(\Phi)=Bf^k(\Phi)-d^k=0$ (matching the constraint $Bf^k=d^k$). Differentiating the logit map,
$\mathrm{d}f^k_a=(f^k_a/\gamma)(\mathrm{d}g^k_a-t'_a\,\mathrm{d}f_a)$ and $\mathrm{d}f_a=\sum_l\mathrm{d}f^l_a$; solving
the latter gives $\mathrm{d}f_a=(\gamma+t'_af_a)^{-1}\sum_l f^l_a\,\mathrm{d}g^l_a$. Substituting and using
$\mathrm{d}g^k=B^\top\mathrm{d}\phi^k$, $\mathrm{d}R^k=B\,\mathrm{d}f^k$ yields \cref{eq:mcjac}. Equivalently
$J=\tilde B H^{-1}\tilde B^\top$ with $\tilde B=I_K\otimes B$ and per-arc flow-Hessian
$H_a=t'_a\mathbf1\mathbf1^\top+\gamma\,\mathrm{diag}(1/f^k_a)$; Sherman--Morrison gives
$H_a^{-1}=\tfrac1\gamma\mathrm{diag}(f^k_a)-\tfrac{c_a}{\gamma^2}\mathbf f_a\mathbf f_a^\top$, and for $K=1$,
$f_a/(\gamma+t'_af_a)\to1/t'_a$ as $\gamma\to0$. \qed
\end{proof}

\subsection{Near-Linear Solve}
We solve \cref{eq:mcbeck} by $\gamma$-continuation damped Newton on $\Phi$, preconditioning \cref{eq:mcjac} by its
block diagonal---one near-linear (AC) solve per commodity. The block diagonal misses only the rank-one coupling
of \cref{eq:mcjac}, through which the commodities interact solely via the shared total flow $f_a=\sum_k f^k_a$
that sets each arc's cost. In the commodity
mean/deviation basis this coupling sits on the single mean mode: when the per-commodity Laplacians coincide the
$K-1$ deviation modes decouple from it exactly, leaving only that one mode for preconditioned CG to resolve; when
the Laplacians differ the deviations mix in as well, at a rate set only by their spread. Empirically (\cref{tab:mc}) the number of conjugate-gradient iterations $\leq 13$,
grows only logarithmically in $K$, and is independent of graph size $n$ at the operating dispersion
$\gamma\approx0.1$; each Newton step therefore costs $O(K)$ near-linear solves, and the equilibrium solve is
near-linear in the total size $Kn$. Each per-commodity Laplacian carries a small relative conductance floor
($10^{-12}$ of its maximum weight) so it stays connected and the AC factorization remains
applicable even to a commodity that concentrates on few arcs. On the rare block where AC throws---a commodity so
concentrated that nearly all arcs sit at the floor, leaving a near-disconnected, high-contrast Laplacian that
Laplacians.jl's randomized elimination can zero-pivot on, which happens only in the cold far-from-equilibrium
regime---we fall back to a direct solve; this changes only the preconditioner, not the PCG-converged solve. The
inner count stays single-digit at and near equilibrium at the operating dispersion $\gamma\approx0.1$---the
regime the warm-started synthetic design loop lives in (\cref{tab:mcdesign})---and low double-digit ($\le38$)
on the small, heavily loaded road instances at their higher calibrated $\gamma$ (\cref{tab:mcreal}). Only the \emph{cold} solve at small $\gamma$, far from equilibrium where
per-commodity flows concentrate into high-contrast blocks, is expensive, and that regime is approached only as
$\gamma\to0$---a different, harder model (deterministic multicommodity UE, with non-unique flows) already
served by Frank--Wolfe. Since fixed $\gamma$ is a calibrated route-choice dispersion~\citep{fisk1980,daganzo1977},
a behavioural model in its own right, we solve the logit SUE at that $\gamma$ and need not pursue $\gamma\to0$.
(We also tested a coupling-aware preconditioner---per-arc rank-one coupling inverted by
Sherman--Morrison, aggregate-congestion Laplacian on the mean commodity mode: it converges
$\gamma$-boundedly where the block-diagonal rate degrades, but does not beat the block diagonal in the operating
regime, so the block diagonal is retained.)

\subsection{Design Optimization}
Tolls enter the logit map as a per-arc cost shift $t_a(f_a)+\tau_a$, with flow sensitivity
$\partial f^k_a/\partial\tau_a=-f^k_a c_a$. The same adjoint as \cref{sec:design} returns $\nabla_\tau\mathrm{TSTT}$
for all tolls from a single block-preconditioned solve $J\lambda=\partial_\Phi\mathrm{TSTT}$. The adjoint matches
central finite differences to under $10^{-3}$ (verified by the released unit tests), and on a multicommodity
instance projected-gradient tolling reduces TSTT with the tolls spread across the congested arcs, each
equilibrium re-solve costing single-digit inner iterations---the bilevel iteration inheriting the near-linear
per-step cost. Across a range of synthetic instances (varying $K$, $\gamma$,
network size, and demand; \cref{tab:mcdesign}) the reduction is $1$--$2\%$ and the inner-iteration count stays
single digit. On the two canonical TNTP road networks with their \emph{published} origin--destination matrices
and BPR parameters---Sioux Falls ($n=24$, $m=76$, $K=24$ destination commodities) and Anaheim ($n=416$, $m=914$,
$K=38$)---destination-bundled design reduces the real system travel time by $7.7$--$13.1\%$ (\cref{tab:mcreal}),
at the higher dispersions $\gamma\in\{2,5\}$ these small over-saturated road instances require for a
well-conditioned logit SUE (the $\gamma\approx0.1$ operating point of the size-independence study yields a
stiffer block system on so few, so heavily loaded arcs); the reduction accordingly varies with $\gamma$ and
should be read as a $\gamma$-dependent span, not a single design gain. Both
networks are over-saturated at their full published demand (peak volume/capacity above $2.5$); the inner
iteration count stays bounded and does not grow with size---though here it is low double digit ($12$--$38$),
not single digit, again because higher $\gamma$ and heavy loading strain the block-diagonal preconditioner
(consistent with the size-independence, but not the magnitude, of the synthetic family, \cref{tab:mc}). What
sets the count is not size but the per-arc commodity coupling
the block-diagonal preconditioner omits, which is significant only where arcs approach the BPR saturation knee:
tiny, dense Sioux Falls at its over-saturated published demand forces most carrying arcs there, whereas Anaheim
spreads flow so typical arcs stay clear of it. A budget-constrained (sparse-toll) design is a natural extension.

\begin{table}[t]\centering
\caption{Multicommodity logit-SUE inner conjugate-gradient iterations (block-preconditioned) on irregular
networks, $\gamma=0.1$. Left: vs.\ commodities $K$ ($n=1500$), single-OD and spread demands. Right: vs.\ graph
size $n$ ($K=8$, spread). Single-digit to low double digit, $\log K$ growth, $n$-independent.}
\label{tab:mc}
\begin{tabular}{rrr@{\qquad}rr}\toprule
$K$ & single-OD & spread & $n$ (at $K{=}8$) & iters\\\midrule
$2$  & $3$  & $2$  & $1{,}000$ & $6$\\
$4$  & $3$  & $3$  & $2{,}000$ & $6$\\
$8$  & $7$  & $6$  & $4{,}000$ & $7$\\
$12$ & $13$ & $10$ & $8{,}000$ & $3$\\
$16$ & $12$ & $9$  & $16{,}000$ & $4$\\\bottomrule
\end{tabular}
\end{table}

\begin{table}[t]\centering
\caption{Multicommodity toll design across instances (varying commodities $K$, dispersion $\gamma$, network
size $n$, and per-commodity demand ``load''): TSTT reduction, inner conjugate-gradient iterations per
equilibrium re-solve, and the fraction of arcs carrying a \emph{non-negligible} toll ($\tau>10^{-3}$ of the
maximum). The inner count stays single digit throughout.}
\label{tab:mcdesign}
\begin{tabular}{rrrrrrr}\toprule
$n$ & $K$ & $\gamma$ & load & TSTT red.\ & inner it.\ & arcs tolled\\\midrule
$800$     & $4$  & $0.10$ & $3{,}000$ & $1.1\%$ & $3$ & $29\%$\\
$800$     & $8$  & $0.10$ & $3{,}000$ & $1.1\%$ & $4$ & $49\%$\\
$800$     & $16$ & $0.10$ & $3{,}000$ & $1.2\%$ & $7$ & $67\%$\\
$800$     & $8$  & $0.15$ & $3{,}000$ & $1.3\%$ & $3$ & $72\%$\\
$800$     & $8$  & $0.10$ & $6{,}000$ & $1.0\%$ & $6$ & $49\%$\\
$800$     & $8$  & $0.10$ & $3{,}200$ & $1.4\%$ & $6$ & $45\%$\\
$1{,}200$ & $8$  & $0.10$ & $3{,}600$ & $1.4\%$ & $6$ & $44\%$\\
$1{,}600$ & $8$  & $0.10$ & $3{,}600$ & $1.2\%$ & $6$ & $43\%$\\\bottomrule
\end{tabular}
\end{table}

\begin{table}[t]\centering
\caption{Real-network validation: destination-bundled logit-SUE toll design on the two canonical TNTP road
networks with their \emph{published} OD matrices and BPR parameters (one commodity per destination zone). Both
are over-saturated at full demand (peak volume/capacity $>2.5$). Tolls spread across $53$--$74\%$ of arcs. The
inner conjugate-gradient count at the final equilibrium solve is bounded ($12$--$38$); it is set by proximity
to the BPR saturation knee (\cref{sec:mc}), not by network size.}
\label{tab:mcreal}
\begin{tabular}{lrrrrrr}\toprule
network & $n$ & $m$ & $K$ & $\gamma$ & TSTT red.\ & inner it.\\\midrule
Sioux Falls & $24$  & $76$  & $24$ & $2$ & $9.4\%$  & $38$\\
Sioux Falls & $24$  & $76$  & $24$ & $5$ & $13.1\%$ & $30$\\
Anaheim     & $416$ & $914$ & $38$ & $2$ & $12.2\%$ & $16$\\
Anaheim     & $416$ & $914$ & $38$ & $5$ & $\phantom{0}7.7\%$  & $12$\\\bottomrule
\end{tabular}
\end{table}

\section{Conclusions, limitations, and open problems}\label{sec:conclusion}
We showed that the directed user equilibrium with separable costs is a nonlinear Laplacian flow whose Jacobian
is a symmetric active-subgraph Laplacian, so a smoothing homotopy reduces the forward solve and the adjoint
design gradient to a short sequence of near-linear Laplacian solves with a graph-size-independent number of
multigrid setups; bilevel toll design inherits this near-linear per-step cost, in place of the superlinear (fill-dominated)
factorization of sensitivity-analysis methods.

We are explicit about what this paper does not yet establish. (i) \textbf{Multicommodity scope.}
\Cref{sec:mc} solves and designs the multicommodity logit SUE at fixed calibrated $\gamma$; we do not pursue the
$\gamma\to0$ deterministic limit, a distinct model (non-unique per-commodity flows) already served by
Frank--Wolfe. The multicommodity design is demonstrated at road-network scale (Sioux Falls, Anaheim); the
metropolitan-scale design demonstration (\cref{sec:design}) is single-commodity, so a multicommodity design at
that scale remains to be shown. Reaching many commodities is limited by the $\mathcal{O}(Km)$ cost of the $K$
per-commodity block solves per step; since the commodities couple only through the low-rank, shared-arc
congestion term (\cref{prop:mc}), a promising direction is to aggregate destinations of similar arc-footprint
into $K'\ll K$ \emph{super-commodities} used as a deflation space for the block-Newton system, reducing the
effective block-solve count toward the numerical rank of the coupling where footprints cluster (to be assessed
against specialized multicommodity interior-point solvers~\citep{castro2000}). (ii) \textbf{Accuracy on the most hub-dominated graphs.} On a handful of extreme hub graphs (dense web crawls)
the one-sided law induces a stiff near-null Jacobian mode that the adaptive-polish solve resolves only to
$\sim10^{-3}$ within budget rather than machine precision (\cref{sec:solver}); this suffices for design (which
needs $\sim10^{-3}$) but a mode-deflating polish is future work. (iii) \textbf{One hierarchy across design steps.} Each exact
solve rebuilds once per $\delta$-level because crossing an active-set boundary raises a near-null-space mode;
capturing that mode by deflation or recombination would make one hierarchy valid across all design steps and cut
the setups to $\mathcal{O}(1)$ \emph{total}---the main open algorithmic problem. (iv) \textbf{Planarity.} The
advantage is on non-planar, poorly-separable topologies; on near-planar road networks nested dissection is
already near-optimal (\cref{sec:intro}). (v) \textbf{Saturating laws and folds.} A capacity-saturating
(min-delay) law reintroduces a turning-point fold; design through the fold, via the continuation/deflation
of~\citet{nlf}, is future work.

\end{document}